\documentclass[11pt,reqno]{amsart}
\usepackage[T1]{fontenc}
\usepackage{lmodern,amsmath,amssymb,mathtools,microtype}
\usepackage[letterpaper,textwidth=6.3in,textheight=8.93in,centering]{geometry}
\usepackage{xcolor}\definecolor{RAink}{HTML}{7800CC}

\numberwithin{equation}{section}
\newtheorem{theorem}{Theorem}[section]

\newtheorem*{conjecture}{Conjecture}
\newtheorem*{question}{Question}
\theoremstyle{remark}

\usepackage[hidelinks,bookmarksnumbered]{hyperref}
\hypersetup{pdftitle={A C1-generic dichotomy: zero Lyapunov exponents or stable ergodicity},
 pdfauthor={Jana Rodriguez Hertz}}

\newcommand{\diff}{\operatorname{Diff}}

\newcommand{\Orb}{\mathcal O}

\newcommand{\ehc}{\operatorname{Ehc}}

\title[A $C^1$-generic dichotomy]{A $C^1$-generic dichotomy: \\zero Lyapunov exponents or stable ergodicity}
\author{Jana Rodriguez Hertz}
\date{}
\address{Department of Mathematics and Shenzhen International Center for Mathematics, Southern University of Science and Technology, Shenzhen, China.}
\email{rhertz@sustech.edu.cn}
\begin{document}
\begin{abstract}
We prove a dichotomy for $C^1$-generic volume-preserving diffeomorphisms
of a closed connected manifold: either all Lyapunov exponents vanish almost
everywhere, or the diffeomorphism is stably ergodic, in fact stably
Bernoulli, and stably nonuniformly Anosov. This is a stable version, in every dimension, of the theorem of
Ma\~n\'e and Bochi on surfaces, and it completes the program on generic
Lyapunov exponents that Ma\~n\'e initiated in 1983. In particular, stably
ergodic diffeomorphisms are $C^1$ dense among the volume-preserving
diffeomorphisms admitting a dominated splitting, as conjectured by
the author and by Avila, Crovisier and Wilkinson. The proof
introduces two techniques: towers whose heights are hyperbolic times,
and the diagonal perturbation.
\end{abstract}
\maketitle

\section{Introduction}\label{sec:conjecture}
At the International Congress of Mathematicians in Warsaw in 1983,
Ricardo Ma\~n\'e initiated a program to study Oseledets' theorem
from the generic viewpoint. In its full generality, Oseledets'
theorem guarantees only a measurable splitting, and the convergence
defining the Lyapunov exponents need not be uniform. Ma\~n\'e
asked whether ``these aspects can be substantially improved by
working under generic conditions''~\cite[p.~1269]{Mane83}.
One of the two settings he proposed was that of a fixed smooth
volume and a $C^1$-generic diffeomorphism preserving it.

The answer he announced for surfaces, whose proof was completed
almost twenty years later by Bochi~\cite{Bochi02}, was remarkable.
A $C^1$-generic area-preserving diffeomorphism of a closed
connected surface either has both Lyapunov exponents equal to
zero almost everywhere or is Anosov.
In the latter case every sufficiently $C^1$-close area-preserving
diffeomorphism of class $C^2$ is again Anosov and hence
ergodic~\cite{Anosov,AS}.

On a surface, then, the presence of a single nonzero exponent
on a set of positive area suffices, generically, to deduce
the ergodicity of nearby smooth conservative maps. We prove
that this implication survives in every dimension, even when
uniform hyperbolicity is lost.

Let $M$ be a closed connected manifold, $m$ a smooth volume of
total mass one, and $\diff^r_m(M)$ the space of $C^r$
diffeomorphisms preserving $m$. We say that $f\in\diff^1_m(M)$
is \emph{stably ergodic} if it has a $C^1$ neighborhood
$\mathcal U$ in $\diff^1_m(M)$ such that every
$g\in\mathcal U\cap\diff^2_m(M)$ is ergodic. We use the same
convention for the other stability properties below.

For nearly thirty years, Anosov diffeomorphisms were the only
known examples of stably ergodic diffeomorphisms. In 1994 Grayson, Pugh
and Shub~\cite{GPS} showed that the time-one map of the
geodesic flow of a closed surface of constant negative
curvature remains ergodic under $C^2$-small perturbations
preserving Liouville measure. This map is partially hyperbolic.
Besides the uniformly contracting and expanding directions,
it has a neutral direction tangent to the flow.

A decade later Tahzibi~\cite{Tahzibi} gave the first examples
beyond partial hyperbolicity. Neither a uniformly contracting
nor a uniformly expanding subbundle survives in his construction.
What does survive is a dominated splitting. Tahzibi asked
whether one could dispense with domination as well.

The answer is negative. The argument of Arbieto and
Matheus~\cite{AM}, combined with Avila's regularization
theorem~\cite{Av} and Teixeira's conservative local
linearization~\cite{Teixeira}, shows that in the absence
of a dominated splitting, arbitrarily small $C^1$
perturbations within the conservative category can produce
a smooth diffeomorphism some iterate of which is the
identity on an open ball. This precludes stable ergodicity.

Recall that a splitting $TM=E\oplus F$ into nontrivial continuous
$Df$-invariant subbundles is \emph{dominated}, written $E\prec F$,
if for some Riemannian metric on $M$~\cite{Gourmelon} and every $x\in M$,
\[
  \|Df_x v\|<\|Df_x w\|
  \qquad(v\in E_x,\ w\in F_x,\ \|v\|=\|w\|=1).
\]
On a surface, the ratio of the two lengths decays exponentially
under iteration, while their product stays bounded above and
away from zero, since area is preserved and the angle between
the two lines is bounded away from zero. Thus $f$ is Anosov.
In higher dimensions a bundle can contract volume exponentially
and still contain exponentially expanding directions.

How frequent, then, is stable ergodicity among diffeomorphisms
admitting a dominated splitting? The examples of N\'u\~nez,
Obata and Jana Rodriguez Hertz~\cite{NORH} give some indication
of its scope. In the isotopy class of every conservative
partially hyperbolic diffeomorphism of a three-manifold they
found a stably ergodic diffeomorphism which is not partially
hyperbolic.

Domination was central to Ma\~n\'e's program from the
outset~\cite{Mane83,Mane96}, both as the regularity he
sought for the Oseledets splitting under generic hypotheses
and as a key ingredient of his perturbation arguments.
Following his program, Bochi and Viana~\cite{BV} proved that
for a $C^1$-generic volume-preserving diffeomorphism the
Oseledets splitting is trivial or dominated along almost
every orbit. The strength of the domination may depend on the
orbit. Avila and
Bochi~\cite{AB} showed that if the set of points with no zero
exponents has positive volume, then, $C^1$-generically, the
restriction to this set is ergodic and almost every orbit
in it is dense in $M$. A dominated splitting along one such
dense orbit extends by continuity to the whole manifold.

What if only \emph{one} exponent is known to be nonzero on a
set of positive volume? The higher-dimensional analogue of
the Ma\~n\'e--Bochi dichotomy, proved in dimension three by
the author~\cite{JRH} and in arbitrary dimension by Avila,
Crovisier and Wilkinson~\cite{ACW16}, answers this question.
A $C^1$-generic
$f\in\diff^1_m(M)$ either has all Lyapunov exponents equal
to zero almost everywhere or is ergodic and \emph{nonuniformly
Anosov}. In the latter case the sums of the negative and of
the positive Lyapunov spaces agree almost everywhere with
the two bundles of a dominated splitting $E^-\prec E^+$ of $TM$.

The analogy with the Ma\~n\'e--Bochi dichotomy was still
incomplete. On a surface, the Anosov alternative has
consequences well beyond the generic diffeomorphism to
which the theorem applies. It guarantees the ergodicity
of \emph{every} area-preserving diffeomorphism of class
$C^2$ in a $C^1$ neighborhood of it. Can one recover this
strength of the surface dichotomy in arbitrary dimension?
In other words, can hyperbolicity be nonuniform and yet
ergodicity be stable throughout the second alternative?

In 2012 the author posed this question to Gabriel N\'u\~nez,
initially in dimension three~\cite{NORH}. For a formulation
in terms of metric entropy, see N\'u\~nez and Jana Rodriguez
Hertz~\cite{NRB,NRS}. Avila, Crovisier and Wilkinson later
formulated the corresponding conjecture in arbitrary
dimension~\cite[Conjecture~2]{ACWadv}.

\begin{conjecture}[Jana Rodriguez Hertz; Avila--Crovisier--Wilkinson]
For a $C^1$-generic $f\in\diff^1_m(M)$, either all Lyapunov exponents of
$f$ vanish almost everywhere, or $f$ is stably ergodic and stably
nonuniformly Anosov.
\end{conjecture}

In terms of approximation, the conjecture asserts that the stably ergodic diffeomorphisms and those admitting a
nontrivial dominated splitting have the same $C^1$ closure. Bochi, Fayad and Pujals~\cite{BFP}
showed that, among stably ergodic conservative
$C^{1+\alpha}$ diffeomorphisms, an open and dense
subset in the $C^1$ topology is nonuniformly Anosov.

We prove the conjecture in the following stronger form.

\begin{theorem}\label{t:goal}
For a $C^1$-generic volume-preserving diffeomorphism $f$ of a
closed connected manifold, either all Lyapunov exponents of $f$
vanish almost everywhere, or $f$ is stably nonuniformly Anosov
and stably ergodic, in fact stably Bernoulli.
\end{theorem}

Theorem~\ref{t:goal} completes Ma\~n\'e's program for volume
in a stable form. Let us return to the two aspects of
Oseledets' theorem that prompted his question in Warsaw.
In the second alternative, once the Lyapunov spaces are
grouped by sign, the splitting extends continuously to the
whole manifold and varies continuously with the
diffeomorphism. There is also a remarkable uniformity in
the Lyapunov exponents themselves. They are uniformly
bounded away from zero, even as the diffeomorphism varies.
More precisely, there exist a $C^1$ neighborhood $\mathcal U$
of $f$ in $\diff^1_m(M)$ and a single $\chi>0$ such that,
for $g=f$ and for every $g\in\mathcal U\cap\diff^2_m(M)$,
\[
       |\lambda_i(g,x)|\ge\chi
       \qquad\text{for every $i$ and $m$-almost every $x$.}
\]

The same neighborhood $\mathcal U$ can be chosen so that
every $g\in\mathcal U\cap\diff^2_m(M)$ is measure-theoretically
isomorphic to a Bernoulli shift, and hence mixing. This is
stable Bernoulliness in the sense of N\'u\~nez and Jana
Rodriguez Hertz~\cite{NRB}. The second alternative of
Theorem~\ref{t:goal} holds on a $C^1$-open and dense
subset of the volume-preserving diffeomorphisms admitting a
dominated splitting.

Since ergodicity is a $G_\delta$ property in
$\diff^1_m(M)$ and $C^2$ diffeomorphisms are dense~\cite{Av}, stable
ergodicity implies generic ergodicity.
Among nonuniformly Anosov diffeomorphisms the Bernoulli property is
also a $G_\delta$, by Yitzchak Shmalo and the author~\cite{RHS}, so
the generic diffeomorphism in the second alternative is itself
Bernoulli.

\subsection{Mechanisms for stable ergodicity}\label{sec:history}\label{sec:manifolds}
The classical model is the Hopf argument: contraction and expansion
transport information along invariant manifolds, while absolute continuity
allows geometric intersections to control measurable invariant sets.
Anosov \cite{Anosov} and Anosov and Sinai \cite{AS} made this mechanism
a source of stable ergodicity for smooth conservative uniformly
hyperbolic systems.
Partial hyperbolicity retains strong contracting and expanding directions
but allows intermediate behavior. Brin and Pesin \cite{BP} developed
its invariant-foliation and ergodic theory; Hirsch, Pugh and Shub
\cite{HPS} developed the invariant-manifold and plaque-family framework
that also applies to dominated splittings. Both foundations matter here:
a locally invariant plaque tangent to a dominated bundle need not be an
invariant strong leaf, and domination alone does not supply a foliation.

The second mechanism is accessibility. Grayson, Pugh and Shub
\cite{GPS} established stable ergodicity for a non-Anosov
example arising as a time-one map of a geodesic flow.
At the 1995 conference in Montevideo in memory of
Ricardo Ma\~n\'e, Pugh and Shub~\cite{PS96} first
conjectured that stable ergodicity is open and dense
among volume-preserving partially hyperbolic
diffeomorphisms. The program they subsequently
proposed~\cite{PS00} divides the problem into two parts.
The first is geometric. A diffeomorphism is accessible if any
two points can be joined by a finite concatenation of arcs
of strong stable and strong unstable leaves. The aim is to
show that stable accessibility is dense. The second is
measure-theoretic. Pugh and Shub conjectured that even
essential accessibility, meaning that every measurable union
of accessibility classes has zero or full volume, implies
ergodicity. Dolgopyat and Wilkinson~\cite{DW} proved $C^1$
density of stable accessibility, including in the conservative
category. Burns and Wilkinson~\cite{BWerg} obtained ergodicity
from essential accessibility under center bunching.
For one-dimensional center, Federico Rodriguez Hertz, Jana
Rodriguez Hertz and Ures~\cite{HHUone} carried out the program
in every $C^r$ topology, $r\ge2$.
Two recent announcements together yield the conclusion of
the Pugh--Shub conjecture in every $C^r$ topology, $r\ge2$,
without restriction on the center dimension. Ziqiang Feng and
Enmu Zhu have announced the $C^r$ density of stable
accessibility \cite{FZ}. Among stably accessible diffeomorphisms,
Burns, Federico Rodriguez Hertz, Jana Rodriguez Hertz, Ures
and Wilkinson have announced that ergodicity, indeed the
Kolmogorov property, holds on a $C^r$-open and dense set \cite{BHHUW}.
The latter result relies on a quantitative form of
accessibility at arbitrarily small scales. On a set of
positive volume, sufficiently short paths along strong
stable and unstable leaves allow one to compare local
densities at successive scales in neighborhoods adapted
to the Lyapunov exponents, without assuming center bunching.

Tahzibi's examples \cite{Tahzibi} required a new mechanism, with no
hyperbolic invariant subbundle and no accessibility. He considers an
open class of conservative diffeomorphisms of tori, obtained by
deforming linear Anosov diffeomorphisms inside small balls, with a
dominated splitting $E^{cs}\prec E^{cu}$. The two bundles contract and
expand only nonuniformly, at almost every point.
Tahzibi obtains stable manifolds of uniform size on a set of positive
leaf volume in the unstable manifold of a fixed point $q$, and shows by
the density of $W^s(q)$ and the inclination lemma that they meet every
disk tangent to $E^{cu}$. Together with absolute continuity, this forces
the uniqueness of the SRB measure, and the ergodicity of volume follows.

A further mechanism, which also requires neither accessibility nor
uniform bundles, is the criterion of Federico Rodriguez Hertz, Jana
Rodriguez Hertz, Tahzibi and Ures \cite{Duke}. It concerns the ergodic
homoclinic classes of a hyperbolic periodic orbit: the set of points
whose Pesin stable manifold meets transversely the unstable manifold of
the orbit, and the set of points whose Pesin unstable manifold meets
transversely its stable manifold. If both sets have positive volume,
they coincide modulo zero and form a hyperbolic ergodic component.
Combined with blenders, which give Pesin disks a definite size, the
criterion yielded $C^1$ density of stable ergodicity for two-dimensional
center \cite{Duke}. It is also the ergodicity criterion with which
Avila, Crovisier and Wilkinson \cite{ACWadv} established $C^1$ density
among partially hyperbolic conservative $C^r$ diffeomorphisms for every
$r>1$, without a restriction on the center dimension. Their result
settles the $C^1$ version of the Pugh--Shub density conjecture.

Outside partial hyperbolicity, Obata
\cite{ObataDS} obtained stable-ergodicity criteria using chain
hyperbolicity and dominated splittings. N\'u\~nez and Jana Rodriguez
Hertz showed that, for $C^1$-generic conservative diffeomorphisms, a
minimal expanding invariant foliation gives stable Bernoulliness in
dimension three \cite{NRB}. Disks of uniform size tangent to the bundles
of a dominated splitting, their intersections with the invariant
manifolds of a periodic orbit, and the criterion of \cite{Duke} are also
the ingredients of the present paper. Unlike~\cite{NRB}, we assume no
globally uniform contracting or expanding bundle.\par
This is a research announcement, explaining the main mechanisms of the proof. The complete proof will be published elsewhere. 

\subsection{Strategy of the proof}\label{sec:strategy}
Let $f$ be a $C^1$-generic diffeomorphism preserving a smooth
probability volume $m$ on a closed connected manifold $M$ of
dimension at least three. Suppose that some Lyapunov exponent
is nonzero on a set of positive volume. By the generic dichotomy
of the author in dimension three~\cite{JRH} and of Avila,
Crovisier and Wilkinson in arbitrary dimension~\cite{ACW16},
$f$ is ergodic and nonuniformly Anosov, with dominated splitting
$TM=E^-\oplus E^+$.

For a regular point $x$, write $W^-(x)$ and $W^+(x)$ for its
Pesin stable and unstable manifolds. They consist of the points
whose orbits approach the orbit of $x$ exponentially in forward
and backward time, respectively. Given a hyperbolic periodic point
$p$ with orbit $\Orb(p)$, consider the two sets of regular points
\[
\begin{aligned}
 \operatorname{Ehc}^+(p)
   &=\{x: W^+(x)\pitchfork W^s(\Orb(p))\ne\varnothing\},\\
 \operatorname{Ehc}^-(p)
   &=\{x: W^-(x)\pitchfork W^u(\Orb(p))\ne\varnothing\}.
\end{aligned}
\]
The \emph{ergodic homoclinic class} of $p$ is
\[
 \operatorname{Ehc}(p)=\operatorname{Ehc}^+(p)\cap\operatorname{Ehc}^-(p).
\]
Ergodic homoclinic classes were introduced by Federico Rodriguez
Hertz, Jana Rodriguez Hertz, Tahzibi and Ures~\cite{HHTUera,Duke}.
For a volume-preserving $C^2$ diffeomorphism, their
criterion~\cite[Theorem~A]{Duke} asserts that if
$\operatorname{Ehc}^+(p)$ and $\operatorname{Ehc}^-(p)$ both have
positive volume, then they coincide modulo zero and
$\operatorname{Ehc}(p)$ is a hyperbolic ergodic component.

The dichotomy recalled above~\cite{JRH,ACW16} gives a geometric
description of the ergodicity of $f$. There is a hyperbolic
periodic point $p$ of $f$ such that
\[
       \dim W^s(p)=\dim E^-
       \qquad\text{and}\qquad
       m(\operatorname{Ehc}(p))=1.
\]
Thus the invariant manifolds of a single periodic orbit meet
those of almost every point, transversely and in both directions.

The periodic orbit persists under perturbation. How much of its
ergodic homoclinic class persists with it? Let $p_g$ denote the
continuation of $p$ for a nearby volume-preserving diffeomorphism
$g$ of class $C^2$. The criterion above ensures that
$\operatorname{Ehc}(p_g)$ is a hyperbolic ergodic component as
soon as it has positive volume. Avila and Bochi~\cite[Lemma~5.1]{AB}
give a quantitative answer. For every $\varepsilon>0$,
\[
         m(\operatorname{Ehc}(p_g))>1-\varepsilon
         \qquad\text{whenever $g$ is sufficiently $C^1$ close to $f$.}
\]

We prove that on a \emph{single} $C^1$ neighborhood of $f$ the ergodic homoclinic class $\ehc(p_g)$ of $p_g$ has \emph{full} volume for every such $g$.

The proof has two main steps. The first is to show that the only
obstruction to stable ergodicity is a proper invariant lamination
made up of entire strong unstable leaves. We prove this by
constructing towers whose base is a limit of disks in the complements
of the classes $\ehc(p_g)$ and whose heights are hyperbolic times, so
that $E^-$ contracts on the way up and $E^+$ expands at the return.
The second step is to exclude this obstruction. For this we introduce
a new technique, the \emph{diagonal perturbation}. Transverse to the
lamination we take the slowest bundle of the finest dominated
splitting. Volume contracts along this bundle, and it admits no
further dominated splitting. Its Lyapunov exponents can therefore be
mixed, and mixing makes them all negative. Since the lamination has
zero volume, the diagonal perturbation performs this mixing along a
whole sequence of smooth maps and controls, in the limit, the
exponents of the invariant measures carried by their laminations.

\subsubsection{A disk of uniform size}
Suppose that for a sequence $g\to f$ the complement of
$\operatorname{Ehc}(p_g)$ has positive volume. How can we detect
this complement at $f$, when its volume tends to zero?

Here we use the full strength of the ergodicity criterion.
Since the two one-sided classes $\operatorname{Ehc}^-(p_g)$
and $\operatorname{Ehc}^+(p_g)$ coincide modulo zero, for
almost every $x$ outside $\operatorname{Ehc}(p_g)$, neither
does $W^-(x)$ meet $W^u(\Orb(p_g))$ transversely nor does
$W^+(x)$ meet $W^s(\Orb(p_g))$ transversely.
It therefore suffices to show that, for almost every $x\in M$,
at least one of these two transverse intersections occurs.

The splitting persists as $E_g^-\oplus E_g^+$, and so does the
domination: at every point, the least expansion of $E_g^+$ exceeds
the greatest expansion of $E_g^-$ by a uniform factor. Taking
logarithms and averaging along an orbit preserves this gap.
Hence, along almost every orbit, either $E_g^+$ expands on
average or $E_g^-$ contracts on average, at a rate bounded away
from zero. In the first case we move backwards along the orbit
until we find a point at which every further backward segment
contracts $E_g^+$ exponentially. In the second case we move
forwards and obtain the analogous estimate on $E_g^-$. The
waiting time may be arbitrarily long. The estimate at the point
we reach gives a disk of uniform radius in the corresponding
Pesin manifold. Domination alone does not guarantee the existence of
such disks in both directions.

Passing to a subsequence and reversing time if necessary,
we obtain unstable disks tangent to $E_g^+$. Each disk misses
$W^s(\Orb(p_g))$, since a crossing would put the original point
in $\operatorname{Ehc}^+(p_g)$. The volumes of the
exceptional sets $M\setminus\ehc(p_g)$ tend to zero, but the radii of these disks
stay bounded away from zero. By continuity of the bundles we
can pass to a $C^1$ limit. We obtain a disk
$D$ tangent to $E^+$ whose interior misses $W^s(\Orb(p))$.
Indeed, any interior intersection would be transverse and
would persist.

\subsubsection{Towers of hyperbolic times: from a disk to a lamination}
The stable manifold of $\Orb(p)$ is dense in $M$
\cite{ArnaudConnections,BC}. Density alone gives no control over the
size of stable disks near the center of $D$. We use the fact that
\emph{every iterate} of the interior of $D$ misses this same
stable manifold. We show that the forward images of $D$ accumulate on
a nonempty proper compact invariant set $\Lambda$ on
which $E^+$ expands uniformly and which contains the
entire strong unstable leaf through each of its points.
 We call such a set a
\emph{proper $E^+$-lamination}. A proper $E^-$-lamination is the
same notion for $f^{-1}$.

We provide a brief explanation of how we obtain this
lamination.
\emph{The key idea is to construct towers whose heights
are the first hyperbolic times.} At the top of each
tower we recover a disk of the original radius, which
serves as the base of the next tower.

The main difficulty is to obtain a uniform bound on
the heights of these towers. Here the choice of the
\emph{first} hyperbolic time is crucial. Until that
time, domination forces exponential contraction along
$E^-$. Arbitrarily high towers would therefore provide
the contraction needed to close an orbit, provided we
could bring the disk at the top back near the base disk 
in a comparatively short time.
We achieve this by working with a minimal compact
family of disks closed under hyperbolic returns.

By backward contraction along $E^+$, bringing the top
disk back near the base disk would give us an orbit segment
with endpoints arbitrarily close to each other. The
contraction along $E^-$ accumulated during the ascent
would suffice to close this segment into a periodic
orbit, despite possible expansion on the way back.

The resulting periodic point would have the same
stable index as $p$ and a stable disk transversely intersecting the
base of the tower, which is tangent to $E^+$. By
genericity, this periodic point would be homoclinically
related to $p$~\cite{AC}.
Hence, by the inclination lemma, $W^s(\Orb(p))$ would
intersect the base disk $D$ transversely, a contradiction.

With the heights of the towers uniformly bounded,
expansion at hyperbolic returns gives uniform expansion
along $E^+$, and the disks retain a uniform size
between returns. Passing to the limit gives the
desired lamination.

Conversely, a proper $E^+$-lamination must miss $W^s(\Orb(p))$.
Otherwise it would contain $\Orb(p)$ and hence its entire
unstable manifold, which is dense.

A proper $E^+$-lamination is the obstruction to stable
ergodicity. Hence it suffices to prove that a generic $f$ has no
proper $E^+$- or $E^-$-lamination.

\subsubsection{Strategy to exclude the obstruction}
We shall prove that, for a $C^1$-generic volume-preserving
diffeomorphism, no global dominated splitting $E\prec F$ admits a
proper $F$-lamination. Such a lamination is defined as before, with
$F$ in place of $E^+$.

The proof is by contradiction. Suppose that proper $F$-laminations
exist for a nonmeager set of diffeomorphisms. A Baire argument gives
a compact region $V\ne M$ and a $C^1$-open family of diffeomorphisms
$g$, each with an $F$-lamination in $V$. For every map of this family
we keep the same names for the bundles: $E$ and $F$, and later $A$
and $C$, denote their continuations. We denote by $\Lambda_g$ the
union of all the $F$-laminations of $g$ in $V$. It is again a proper
$F$-lamination.

We first look at the directions transverse to the leaves. On the
lamination $F$ expands uniformly and the map preserves volume. Hence
volume contracts exponentially along $E$. This does not mean that $E$
contracts. Some of its directions may expand, even uniformly. Indeed,
over the lamination $E$ may admit a dominated splitting
$E=A\oplus C$, with $A\prec C\prec F$, in which $C$ expands
uniformly. No perturbation can change this. We cannot expect,
therefore, to obtain contraction along all of $E$.

What we can control is the slowest part of $E$. Among the dominated
splittings $E=A\oplus C$ that persist on an open family, we choose
one with $\dim A$ as small as possible. The case $A=E$ is allowed.
Volume still contracts exponentially along $A$. Moreover, by
minimality, no dominated splitting of $A$ persists on an open family.
This is what makes it possible to mix the Lyapunov exponents along
$A$, and so to make them all negative.

Our aim is to find a disk tangent to $A$ inside the lamination. The
contradiction will come from it. We shall obtain it as a stable disk 
at a typical point of an invariant measure supported on $\Lambda_g$
whose Lyapunov exponents along $A$ are negative. The measures we use
are the Gibbs $F$-states. These are the invariant probability
measures on $\Lambda_g$ whose conditional measures along the leaves
are absolutely continuous with respect to leaf volume. They exist for
every $g$ of class $C^2$~\cite{PS}.

The argument now runs as follows. With the diagonal perturbation we
obtain a $C^1$-open set of maps in which, for every $C^2$ map, all
the Lyapunov exponents along $A$ are negative for every Gibbs state,
with the same bound for all of them. From this uniform bound we
obtain, for each of these Gibbs states, stable disks tangent to $A$
whose size depends neither on the measure nor on the map. A stable
disk through a point of the lamination need not lie in the
lamination. We prove, however, that arbitrarily $C^1$-close to a
generic $f$ of this open set there are $C^2$ maps $g$ whose ergodic
Gibbs states satisfy Pesin's entropy formula. By Ledrappier and
Young~\cite{LY}, the support of such a state contains the stable
manifolds of almost all its points. For these maps the disks lie in
$\Lambda_g$. Since their size does not depend on $g$, we can pass to
the limit and obtain a disk tangent to $A$ inside $\Lambda_f$.

If $A=E$, this disk and the leaves through its points fill an open
set. This is impossible, because $f$ is transitive~\cite{BC} and
$\Lambda_f\ne M$.

If $A\ne E$, the disk and the leaves do not fill an open set, since
the directions of $C$ are missing. In this case we use the towers
again, now for $f^{-1}$. Starting from the disk, they give a compact
invariant subset of $\Lambda_f$ made up of entire strong stable
leaves tangent to $A$. Having such a set is a property that passes to
$C^1$ limits, so every map of our open set has one. Using Gibbs
states for the inverse, we show that every map of the open set has a
compact invariant set in $V$ that contains both the strong stable and
the strong unstable leaves through each of its points. This
contradicts a theorem of Avila, Crovisier and
Wilkinson~\cite[Corollary~E]{ACW}: the maps with such a set form a
set with empty interior.

\subsubsection{The diagonal perturbation: one perturbation for all the measures}
In this subsection we make all the Lyapunov exponents along $A$
negative. If $\dim A=1$ there is nothing to do: $A$ already contracts
uniformly. If $\dim A\ge2$, volume contracts along $A$, so it
suffices to mix its exponents. This is possible because no dominated
splitting of $A$ persists on an open family. To do it we introduce a
new technique, the \emph{diagonal perturbation}. It consists of
$C^1$-small conservative perturbations performed along a whole
sequence of smooth maps, and it controls at once all the Gibbs states
of the perturbed maps. The outcome is a $C^1$-open set of maps in which every
Gibbs state of every $C^2$ map has stable disks tangent to $A$, of a
size that depends neither on the map nor on the measure. The generic
$f$ of the next subsection is taken in this open set. It is a limit
of $C^2$ maps of the set, and their disks converge to a disk in the
lamination of $f$.

Our diagonal perturbation builds on the techniques of Bochi and
Viana~\cite{BV} and of Bochi~\cite{Bochi}. Small rotations of the
derivative can turn the faster directions of $A$ towards the slower
ones. Finitely many such rotations on each long orbit segment bring
all the growth rates along $A$ close to their average. The orbit
segments are organized in towers with disjoint levels, so that the
rotations made on different segments do not interfere.

A perturbation of the map produces these rotations at most points,
but not at every point. For Bochi and Viana it suffices that the
rotations fail only on a set of small volume, because their measure
is the volume, which is the same before and after perturbing. Our
measures are the Gibbs states of the perturbed map. They are not
known before perturbing, and they may be carried by a set of zero
volume.

The diagonal perturbation is designed for this situation. It produces
the rotations on most of \emph{every} expanding leaf, and not merely
on most of the volume. A Gibbs state is absolutely continuous along
the leaves, and we show that its densities are almost constant on
short pieces of leaf. It therefore gives small mass to the points
where the rotations fail, even if its support has zero volume.
Moreover, we do not perturb once: we use a whole sequence of
perturbations, which displace the points less and less. We prove that
the Gibbs states of the perturbed maps then accumulate on Gibbs
states of the original map, and this is how we control them without
knowing them beforehand. From some point of the sequence on, all the
Lyapunov exponents along $A$ are negative for every Gibbs state of
the perturbed map, with a bound that does not depend on the measure.

This bound persists for every $C^2$ map in a $C^1$ neighborhood of
the perturbed map, by compactness and the partial entropy argument of
Yang~\cite{Yang}. Take such a map and one of its ergodic Gibbs
states. A typical orbit of this state contains a point at which all
the forward iterates contract $A$ at a fixed exponential rate. At
this point there is a stable disk tangent to $A$ whose size depends
only on that rate and on bounds common to all these maps. It
therefore depends neither on the map nor on the measure.

\subsubsection{A stable disk inside the lamination}
In this subsection we find a disk tangent to $A$ inside the
lamination of a generic map. This is part of the second step of the
strategy, and it ends the proof when $A=E$.

Let $f$ be a $C^1$-generic map in the open set obtained in the
previous subsection. We approximate $f$ by $C^2$ maps $g$ of this
open set, which is possible by the regularization theorem of
Avila~\cite{Av}. Every ergodic Gibbs state of each $g$ has a stable
disk tangent to $A$, and all these disks have the same size. What
remains to be shown is that such a disk lies in the lamination
$\Lambda_g$. The disk for $f$ is then obtained as a limit.

A stable disk through a point of $\Lambda_g$ need not be contained in
$\Lambda_g$. To place it there we use Pesin's entropy formula~\eqref{e:pesin}. We
prove that the maps $g$ can be chosen so that every ergodic Gibbs
$F$-state $\mu$ on a lamination in $V$ satisfies
\begin{equation}\label{e:pesin}
  h_\mu(g)=\sum_{\lambda_i(\mu)>0}\lambda_i(\mu),
\end{equation}
where $h_\mu(g)$ is the entropy of $\mu$ and the $\lambda_i(\mu)$ are
its Lyapunov exponents, counted with multiplicity. Entropy does not
change under time reversal and, since $g$ preserves volume, the
Lyapunov exponents add up to zero. Formula~\eqref{e:pesin} therefore
holds for $g^{-1}$ as well. By the theorem of Ledrappier and
Young~\cite{LY}, the support of such a state then contains the Pesin
stable manifolds of almost all its points.

For each $g$ we choose an ergodic Gibbs $F$-state on $\Lambda_g$,
and we take the stable disk tangent to $A$ given by the previous
subsection, at a point of a typical orbit. This disk is contained in
the Pesin stable manifold of the point, hence in the support of the
state and in $\Lambda_g$. Since the size of these disks does not
depend on $g$, a subsequence of them converges to a disk tangent to the bundle 
$A$ of $f$. The strong unstable leaves tangent to $F$ vary continuously
with the point and the map, so any limit of the laminations is again
a lamination in $V$. The limit disk therefore lies in $\Lambda_f$.

If $A=E$, this disk has dimension $\dim E$ and is transverse to $F$.
Together with the leaves through its points it fills an open set.
This is impossible, because $f$ is transitive and $\Lambda_f\ne M$.

\subsubsection{Towers again: recovering both families of leaves}
This subsection treats the remaining case $A\ne E$. The disk tangent to $A$ found
above and the unstable leaves through its points do not fill an open
set, because the directions of $C$ are missing. We reach a
contradiction in a different way. We produce a compact invariant set
that contains, through each of its points, both the strong stable
leaf tangent to $A$ and the strong unstable leaf tangent to $F$. Such
sets, called {\em bisaturated}, can be excluded by~\cite[Corollary~E]{ACW}.

We first use the towers again, now for $f^{-1}$. They take us from
the single disk to a compact invariant subset of $\Lambda_f$ made up
of entire strong stable leaves tangent to $A$.

There is an important difference between the two uses of the towers.
This time the disk lies in a proper compact invariant set, so all its
iterates and their limits lie in the same set. If the towers had
unbounded heights, closing an orbit would produce a saddle $q$ of $f$
of stable index $\dim A$ whose unstable manifold meets a limiting
disk transversely. By the inclination lemma, the backward iterates of
this disk would accumulate on the entire stable manifold of $q$. Thus
$\Lambda_f$ would contain $W^s(\Orb(q))$, which is
dense~\cite[Theorem~4.2]{AB}. This contradiction bounds
the heights of the towers.

To have a nonempty compact invariant set in $V$ made up of entire
strong stable leaves tangent to $A$ is a property that passes to
$C^1$ limits. Since the generic maps of our open set have such a set,
so does every map of this open set. The set need not contain the
strong unstable leaves through its points. We show that every map of
the open set has a bisaturated set.

Take in the open set a $C^2$ map $g$ for which the entropy
formula~\eqref{e:pesin} holds for the Gibbs states of $g^{-1}$ along
the leaves tangent to $A$. Averaging in backward time the volume of a
strong stable disk of its set, and taking an ergodic component of a
limit, we obtain such a Gibbs state. Its support is contained in $V$
and contains the entire strong stable leaf through each of its
points. By~\eqref{e:pesin} and~\cite{LY}, it also contains the Pesin
unstable manifolds of almost all its points, hence the strong
unstable leaves tangent to $F$ through these points. By continuity,
the support is bisaturated. There are such maps $g$ arbitrarily
$C^1$-close to every map of the open set, and having a bisaturated
set also passes to $C^1$ limits. Every map of the open set therefore
has one. But by~\cite[Corollary~E]{ACW} the maps with a bisaturated
set form a set with empty interior. This is the contradiction.

\subsubsection{Conclusion of the proof}
We return to the generic $f$ of the theorem and to its splitting
$E^-\prec E^+$. By the second step of the proof, $f$ has no proper
$E^+$-lamination and no proper $E^-$-lamination. By the first step,
this gives $m(\operatorname{Ehc}(p_g))=1$ for every volume-preserving
$C^2$ map $g$ sufficiently $C^1$-close to $f$. In particular every
such $g$ is ergodic.

It remains to bound the Lyapunov exponents. For a sufficiently large
fixed iterate of $f$, the logarithm of the greatest expansion on
$E^-$ has negative integral, and that of the least expansion on $E^+$
has positive integral. These strict inequalities persist for the maps
$g$ close to $f$. Since $g$ is ergodic, they give a bound away from
zero for its Lyapunov exponents, and this bound does not depend
on $g$.

Finally, as in the work of N\'u\~nez and the author~\cite{NRB},
the homoclinic relations between the \emph{individual points} of
$\Orb(p)$~\cite{AC} make every power of $g$ ergodic, and $g$ is
therefore Bernoulli by Pesin's theorem~\cite{Pes77}.

\subsection{Higher regularity: two questions}\label{sec:higher}
The proof of Theorem~\ref{t:goal} uses the $C^1$ topology at many
points. This leaves open the following question.

\begin{question}[$C^r$ density]
Let $r\ge2$. Is stable ergodicity $C^r$ dense among the
diffeomorphisms in $\diff^r_m(M)$ admitting a nontrivial global
dominated splitting?
\end{question}

On surfaces the answer is affirmative, since
domination implies uniform hyperbolicity. In the
partially hyperbolic setting the question extends the one raised by
Pugh and Shub~\cite{PughShub}. That question was settled for
one-dimensional center by Federico Rodriguez Hertz, Jana Rodriguez
Hertz and Ures~\cite{HHUone}. For arbitrary center dimension, it was
recently announced by Ziqiang Feng and Enmu Zhu~\cite{FZ} that stable
accessibility is $C^r$ dense, and by Burns, Federico Rodriguez Hertz,
Jana Rodriguez Hertz, Ures and Wilkinson~\cite{BHHUW} that ergodicity
is $C^r$-open and dense among stably accessible partially hyperbolic
diffeomorphisms. This settles the Pugh--Shub conjecture in its
original formulation. It does not yet answer our question, because
the open sets in these announcements are open in the $C^r$ topology,
while stable ergodicity as defined in Section~\ref{sec:conjecture}
requires a $C^1$ neighborhood.

Domination excludes a familiar obstruction to ergodicity in higher regularity, namely a positive-volume family of invariant
tori of codimension one as in KAM theory~\cite[Section~6]{PC}. Even one
such torus on which the dynamics is smoothly conjugate to a
translation carries an invariant measure with all Lyapunov
exponents zero. The tangential exponents vanish by conjugacy
and the remaining exponent vanishes by volume preservation.

There is a related question in the opposite direction. The
\emph{Pesin region} of $f$ is the set of regular points at
which every Lyapunov exponent is nonzero.

\begin{question}
Let $r\ge2$. Is there a $C^r$-open set $\mathcal V\subset\diff^r_m(M)$
such that the Pesin region of every $f\in\mathcal V$ has positive volume
and no $f\in\mathcal V$ admits a nontrivial global dominated splitting?
\end{question}

The distinction between the two topologies is important here.
In a $C^1$-open family, the theorem of Avila and Bochi~\cite{AB}
gives a dominated splitting for generic members under the
positive-volume hypothesis. In a finer topology the answer to our
question seems to be affirmative, but no example is known to the
author.

The abundance of diffeomorphisms with a Pesin region of positive
volume is a problem going back to Pesin~\cite{Pes77,Pes07}.
Two conjectures discussed by Pesin and Climenhaga~\cite[Conjectures~4.2 and~4.4]{PC}
predict that such diffeomorphisms are dense in $\diff^{1+\alpha}_m(M)$
and that they form a residual set in a $C^{1+\alpha}$ neighborhood
of any map with all exponents nonzero almost everywhere.

On surfaces, by Pesin's entropy formula~\cite{Pes77},
the Pesin region has positive area if and only if the
metric entropy with respect to area is positive.
Consider the open set of smooth area-preserving
diffeomorphisms having an elliptic periodic point.
None of them admits a dominated splitting. By Berger
and Turaev~\cite[Theorem~A]{BT}, those having a Pesin
region of positive area are $C^\infty$ dense in this
open set. An affirmative answer to our question in
the $C^\infty$ topology would follow if this dense
set had nonempty interior.

Of particular interest in this context is the recently announced
solution of Sinai's conjecture on the standard map
$S_k$ of $\mathbb T^2$. Sinai conjectured that its
metric entropy is positive for a set of parameters
of positive Lebesgue measure~\cite[Conjecture~0.4]{BT}.
In fact, the metric entropy is positive for every
sufficiently large $k$~\cite{OAIstandard}, and
Slijep\v{c}evi\'c~\cite{Slijepcevic} subsequently
proved that $h_m(S_k)=\log k+O(1)$.
Since the standard map acts unipotently on first
homology, neither it nor any nearby area-preserving
diffeomorphism admits a dominated splitting.
It would therefore suffice to establish the persistence
of positive metric entropy under arbitrary sufficiently
small $C^r$ area-preserving perturbations for a single
such parameter. Neither result establishes this
persistence.

In higher dimensions one cannot ask that the dominated
splitting separate the negative from the positive
exponents. In the example of Berger and
Carrasco~\cite{BeCa} on $\mathbb T^4$ the two center
exponents have opposite signs almost everywhere,
robustly in the $C^2$ topology, yet the center bundle
admits no dominated splitting. The diffeomorphism is,
however, partially hyperbolic and hence admits a global
dominated splitting. Obata~\cite{ObataBC} proved that
ergodicity also persists under $C^2$-small conservative
perturbations of this example.

For endomorphisms the answer to the analogous question
is positive even in the $C^1$ topology. Andersson,
Carrasco and Saghin~\cite{ACS} constructed $C^1$-open
families of area-preserving endomorphisms of
$\mathbb T^2$ that are nonuniformly hyperbolic and
admit no dominated splitting.

\section*{AI USE DECLARATION}

I formulated the original conjecture in dimension three
in 2012 and developed the strategy of the proof in
arbitrary dimension. The two main constructions of this
paper, the towers whose heights are hyperbolic times
and the diagonal perturbation, are my own. I also
proposed using conditional densities along expanding
leaves to control simultaneously the Gibbs states of
the perturbed maps.

I used ChatGPT (OpenAI) and Claude (Anthropic) in
developing parts of the proof and preparing this
announcement. ChatGPT assisted with the technical
development of both constructions and proposed the
argument for the entropy formula~\eqref{e:pesin}.
Claude contributed to the localization estimates
for the diagonal perturbation. Both models assisted
with literature searches and drafting.

I substantially revised the resulting text and take
full responsibility for the mathematics, the exposition
and the accuracy of the references.

\end{document}